\documentclass[12pt]{amsart}

\usepackage[T1]{fontenc}
\usepackage{amsmath,amssymb,amsthm}
\usepackage{booktabs}
\usepackage[hidelinks]{hyperref}
\usepackage{enumitem}

\usepackage{graphicx}

\makeatletter
\@namedef{subjclassname@2020}{%
  \textup{2020} Mathematics Subject Classification}
\makeatother

\usepackage[T1]{fontenc}

\newtheorem{theorem}{Theorem}[section]
\newtheorem{corollary}[theorem]{Corollary}
\newtheorem{lemma}[theorem]{Lemma}
\newtheorem{proposition}[theorem]{Proposition}

\theoremstyle{definition}

\newcommand{\NN}{\mathbb{N}_0}
\newcommand{\Gaps}{\mathcal{G}}
\newcommand{\Tri}{\mathcal{T}}
\newcommand{\Drop}{\mathcal{D}}

\DeclareMathOperator{\area}{area}
\DeclareMathOperator{\Ap}{Ap}

\numberwithin{equation}{section}

\begin{document}

\title[The decrease in the Frobenius number]{The Decrease in the Frobenius Number after Adjoining a Gap}

\author[Y.B.Zhou]{Yangbiao Zhou}
\address{Department of Mathematics and Statistics,Hainan University, 58 Renmin Avenue,Haikou 570228, Hainan, P. R. China}
\email{zhouyangbiao520@gmail.com}
\date{}

\begin{abstract}

Let $a<b$ be coprime positive integers with $a\geq2$. For each gap $c$ of $\langle a,b\rangle$, we consider
the difference $F(a,b)-F(a,b,c)$. By enumerating lattice points in a triangle and constructing the  corresponding Ap\'ery sets, we obtain a limiting distribution for this difference divided by $ab$, with each gap counted once. The uniform error is of order $1/a$, independently of $b$. Furthermore, we derive an explicit formula for the distribution function on $[0,1/2]$ and show that the mean of the normalized difference tends to $2\zeta(2)\zeta(3)/(3\zeta(5))-1$.
\end{abstract}


\maketitle

\section{Introduction}
For positive integers $a_1,\ldots,a_k$ with greatest common divisor one, let $\langle a_1,\ldots,a_k\rangle$
denote the set of all their nonnegative integer combinations. The positive integers outside this set are called its gaps, and the largest gap is the Frobenius number $F(a_1,\ldots,a_k)$, with the convention that $F=-1$ if
there are no gaps. For two coprime integers $2\leq a<b$, the Frobenius number and the number of gaps are $ab-a-b$ and $(a-1)(b-1)/2$, respectively. In this paper, we fix $a$ and $b$ and investigate the change in the Frobenius number as the third generator runs through the gaps of $\langle a,b\rangle$.

Throughout this paper, we write $\NN=\{0,1,2,\ldots\}$, $S=\langle a,b\rangle$, $\Gaps=\NN\setminus S$ and $F_0=F(a,b)$. Clearly, adjoining an element of $S$ leaves the semigroup unchanged. For $c\in\Gaps$, however, the ordering of the gaps does not necessarily agree with the ordering of the resulting Frobenius numbers. For instance, when $a=5$ and $b=7$, we have $F(5,7)=23$, whereas
\[
F(5,7,13)=16,\quad
F(5,7,16)=18,\quad
F(5,7,18)=16.
\]
It is therefore natural to consider the distribution of the difference $F_0-F(a,b,c)$ over the entire gap set
$\Gaps$. To this end, we introduce the normalized difference and its associated distribution function
\begin{equation}\label{sample}
D_{a,b}(c)=\frac{F_0-F(a,b,c)}{ab},
\qquad
\Phi_{a,b}(t)=\frac{\#\{c\in\Gaps:D_{a,b}(c)\leq t\}}{|\Gaps|}.
\end{equation}
Thus each gap is counted once, including $1$ and the gaps having a common factor with either $a$ or $b$.

Several approaches have been developed for determining the Frobenius number of three positive integers.
Brauer and Shockley \cite{BS} established a characterization in terms of the least representatives of residue classes, while Denham \cite{Denham} obtained short generating functions for the corresponding semigroup algebras. Aguil\'o and Mariju\'an \cite{AM} investigated numerical semigroups with three generators by means of $L$-shapes, which provide a geometric description of the associated Ap\'ery sets. These results suggest that lattice point enumeration can be used to study the variation of the Frobenius number as one of the generators varies.

The distribution of Frobenius numbers has also attracted considerable attention. Marklof \cite{Marklof} studied the asymptotic distribution of normalized Frobenius numbers over primitive integer tuples in expanding regions. Ustinov \cite{Ustinov} obtained an explicit density in the three-variable case, and Li \cite{Li} established an effective limit theorem. In these problems, the usual normalization in three variables involves $\sqrt{abc}$. In the present setting, the first two generators are fixed at each stage, and the set of
admissible values of the third generator depends on the numerical semigroup generated by the first two.
This dependence enables us to express the distribution in \eqref{sample} through the enumeration of lattice
points in a fixed triangular region. Our main results are as follows.

\begin{theorem}\label{main}
There exists a continuous distribution function $\Phi$ supported on $[0,1]$ such that, for coprime integers
$4\leq a<b$,
\begin{equation}\label{rate}
\frac{1}{8a}\leq \sup_{t\in\mathbb R}|\Phi_{a,b}(t)-\Phi(t)| \leq \frac{2}{a}+\frac{2}{b}.
\end{equation}
The upper estimate also holds for $a=2,3$. Let $u_+=\max\{u,0\}$ and $\tau_n=(n-1)/(2n)$. For $0\leq t\leq1/2$, we have
\begin{equation}\label{spline}
\Phi(t)=4\bigl(\zeta(2)-1\bigr)t+\bigl(4-2\zeta(2)-2\zeta(3)\bigr)t^2-\sum_{\substack{n\geq3\\n\ \mathrm{odd}}} \frac{4n(t-\tau_n)_+^2}{(n-1)(n^2+n+2)}.
\end{equation}
Here $\zeta$ denotes the Riemann zeta function.
\end{theorem}

\begin{theorem}\label{mean}
Uniformly for coprime integers $2\leq a<b$, we have
\begin{equation}\label{average}
\frac{1}{|\Gaps|}\sum_{c\in\Gaps}\bigl(F_0-F(a,b,c)\bigr)=\left(\frac{2\zeta(2)\zeta(3)}{3\zeta(5)}-1\right)ab+O(b).
\end{equation}
\end{theorem}

Theorem~\ref{main} shows that the order of uniform convergence is exactly $1/a$, independently of the growth of $b$. For instance, the limiting proportion of gaps for which the decrease in the Frobenius number is at most $ab/4$ is
\[
\Phi\left(\frac14\right)=\frac{7\zeta(2)-\zeta(3)-6}{8}=0.539060\ldots ,
\]
on the other hand, we applies Theorem~\ref{mean} and gives the asymptotic mean decrease $0.271258\ldots\,ab$. Both results follow from a common representation of the gaps by lattice points. We first associate each gap with a rational interval and construct its corresponding Ap\'ery set by means of neighbouring Farey fractions. The resulting piecewise affine function determines the limiting distribution, and the evaluation of its integral over the triangular region yields the asymptotic formula for the mean.

\section{The Lattice Points Associated with the Gaps}
For positive integers $a,b,c$, let
\[
p_{a,b,c}(m)=\#\left\{(u,v,w)\in\NN^3:au+bv+cw=m\right\}.
\]
The function $p_{a,b,c}(m)$ enumerates the lattice points in the $m$-th dilate of the rational triangle
$\{(u,v,w)\in\mathbb R_{\geq0}^3:au+bv+cw=1\}$. Its generating function is
\[
\sum_{m\geq0}p_{a,b,c}(m)z^m=\frac{1}{(1-z^a)(1-z^b)(1-z^c)}.
\]
By fixing the last coordinate $w$, we obtain
\[
p_{a,b,c}(m)=\sum_{k=0}^{\lfloor m/c\rfloor}p_{a,b}(m-kc),
\]
which corresponds to the decomposition $\langle a,b,c\rangle=\bigcup_{k\geq0}(kc+S)$. Whenever $qc\in S$, one has $(k+q)c+S\subseteq kc+S$ for every $k\geq0$. Consequently, it is sufficient to consider the first
$q$ translates of $S$, where $q$ is the least positive integer satisfying $qc\in S$. To determine this integer,
we begin with a triangular representation of the gaps of $S$.
\begin{lemma}\label{grid}
Let
\[
\Tri=\{(x,y)\in\mathbb R^2:0<x<y<1\}.
\]
The grid points $(x,y)=(i/a,j/b)$ in $\Tri$ correspond bijectively to the gaps of $S$ through the relation
\begin{equation}\label{gap-map} 
c=aj-bi=ab(y-x).
\end{equation}
Moreover, for every integer $k\geq1$,
\begin{equation}\label{multiple}
kc\in S \quad\Longleftrightarrow\quad [kx,ky]\cap\mathbb Z\neq\varnothing.
\end{equation}
\end{lemma}
\begin{proof}
For a positive integer $c$, choose the unique integer $0\leq i<a$ for which $aj=c+bi$ with $j$ integral. The existence and uniqueness of $i$ follow from $\gcd(a,b)=1$. All integer solutions of $au+bv=kc$ are given by
\[
(u,v)=(kj-bm,am-ki),\qquad m\in\mathbb Z.
\]
Both coordinates are nonnegative precisely when $ki/a\leq m\leq kj/b$, which proves \eqref{multiple}. For $k=1$, this interval contains no integer if and only if $i>0$ and $j<b$. Since $c>0$ implies $i/a<j/b$, the correspondence in \eqref{gap-map} is bijective.
\end{proof}

The grid in the open unit square contains no points on the diagonal, and the reflection $(x,y)\mapsto(1-x,1-y)$ interchanges its two halves. This immediately gives $|\Gaps|=(a-1)(b-1)/2$. Furthermore, the largest gap corresponds to the lattice point $(i,j)=(1,b-1)$. For every gap $c=aj-bi$, the difference
\[
F_0-c=(b-1-j)a+(i-1)b
\]
belongs to $S$, showing that the addition of any gap makes $F_0$ representable.

It follows from Lemma~\ref{grid} that the least positive integer $q$ satisfying $qc\in S$ is the least denominator of a fraction contained in $[x,y]$. The distribution of such denominators was studied by Baney, Beslin and De Angelis \cite{BBD} through a Farey tree partition. Here we adopt an endpoint convention appropriate for closed intervals. For each ordered coprime pair $r,s\geq1$, let $0\leq\ell/r<h/s\leq1$ satisfy
$rh-s\ell=1$. These fractions are uniquely determined, since $s\ell\equiv-1\pmod r$ and $0\leq\ell<r$.
Putting $p=\ell+h$ and $q=r+s$, we define
\begin{equation}\label{rectangle}
R_{r,s}=\left\{(x,y)\in\Tri: \frac{\ell}{r}<x\leq\frac pq \leq y<\frac hs\right\}.
\end{equation}
The fractions $\ell/r$ and $h/s$ are the parents of their mediant $p/q$.
\begin{lemma}\label{partition}
The regions $R_{r,s}$ form a disjoint partition of $\Tri$. For every $(x,y)\in R_{r,s}$, the mediant $p/q$ is the unique fraction of least positive denominator in $[x,y]$.
\end{lemma}
\begin{proof}
Choose a reduced fraction $p/q$ of least denominator in $[x,y]$. Take $1\leq r<q$ satisfying $pr\equiv1\pmod q$ and set
\[
\ell=\frac{pr-1}{q},\qquad s=q-r,\qquad h=p-\ell.
\]
Then $rh-s\ell=1$. The two parent fractions lie strictly outside $[x,y]$ by the minimality of $q$. Conversely, if $m/k$ lies strictly between the parents and $k>0$, then
\[
k=s(rm-\ell k)+r(hk-sm)\geq s+r.
\]
Equality forces both positive integers in parentheses to be one. Hence $m=\ell+h$ and $k=r+s$, which proves the uniqueness of the mediant and the corresponding partition.
\end{proof}
To describe the position of a point within $R_{r,s}$, we introduce the coordinates
\begin{equation}\label{UV}
U=q(rx-\ell), \qquad V=q(h-sy).
\end{equation}
Under this transformation, the image of $R_{r,s}$ is $(0,1]^2$ with the single point $(1,1)$ omitted. Its side lengths in the original coordinates are $1/(rq)$ and $1/(sq)$, so that $\area(R_{r,s})=1/(rsq^2)$. We define a function on $\Tri$ by the following expression on each rectangle,
\begin{align}
\Drop(x,y)&=d+\alpha U+\beta V+\frac{\min\{U,V\}}q,\label{function}\\
d&=\frac{(r-1)(s-1)}{rs},\qquad \alpha=\frac{s-1}{rq},\qquad \beta=\frac{r-1}{sq}.\notag
\end{align}
The coefficients depend only on the denominators of the parent fractions. The following proposition relates
this function to the normalized Frobenius difference.
\begin{proposition}\label{exact}
For every gap $c=aj-bi$ of $S$, we have
\[
D_{a,b}(c)=\Drop\left(\frac ia,\frac jb\right).
\]
\end{proposition}
\begin{proof}
We construct the $L$-shape associated with the residue classes modulo $c$ directly from the parents of $p/q$. Put
\[
A=rj-\ell b,\qquad B=ha-si,\qquad W=hb-sj,\qquad Z=ri-\ell a.
\]
These four integers are positive. Using $rh-s\ell=1$ and $c=aj-bi$, we obtain
\begin{align}
Aa-Zb&=rc, \qquad Bb-Wa=sc, \qquad AB-WZ=c,\label{relations}\\
A-W&=qj-pb\geq0,\qquad B-Z=pa-qi\geq0.\notag
\end{align}
In particular, $(A-W)a+(B-Z)b=qc$. Consider the following $L$-shaped region,
\[
L=\bigl([0,A)\times[0,B)\bigr)\setminus \bigl([A-W,A)\times[B-Z,B)\bigr).
\]
Since $AB-WZ=c$, the region $L$ contains exactly $c$ integer points. We claim that the corresponding weights $ua+vb$ are the least representatives of $S_c=\langle a,b,c\rangle$ modulo $c$.

For $u,v\in\NN$, replace $(u,v)$ by $(u-A,v+Z)$ whenever $u\geq A$, or by $(u+W,v-B)$ whenever
$v\geq B$. If the point belongs to the deleted corner, subtract $(A-W,B-Z)$. By \eqref{relations}, these
operations preserve the residue modulo $c$ and decrease the weight by $rc$, $sc$ or $qc$, respectively.
All coordinates remain nonnegative, so the reduction terminates at an integer point of $L$. Since $S$ contains all sufficiently large integers, every residue modulo $c$ occurs among the nonnegative weights. The equality $|L\cap\mathbb Z^2|=c$ therefore gives precisely one point in each residue class. Removing copies of $c$ before applying the reductions proves minimality for every element of $S_c$.

The weights associated with the integer points of $L$ thus form the Ap\'ery set
\[
\Ap(S_c,c)=\{m\in S_c:m-c\notin S_c\}.
\]
Summing the generating functions of the two rectangles, we obtain the Hilbert series
\begin{equation}\label{hilbert}
\sum_{m\in S_c}z^m=\frac{\sum_{(u,v)\in L\cap\mathbb Z^2}z^{ua+vb}}{1-z^c}=\frac{(1-z^{Aa})(1-z^{Bb})-z^{qc}(1-z^{Wa})(1-z^{Zb})}{(1-z^a)(1-z^b)(1-z^c)}.
\end{equation}
The terms of degree $Aa+Bb$ cancel. The highest remaining degree of the numerator is $Aa+Bb-\min\{Wa,Zb\}$, which exceeds $Aa$, $Bb$ and $qc$ by \eqref{relations} and the positivity of $W$ and $Z$. Multiplication by $1-z^c$ gives the generating polynomial of the Ap\'ery set, whose degree is $F(a,b,c)+c$. Hence we recover the usual $L$-shape formula \cite{AM},
\begin{equation}\label{F}
F(a,b,c)=Aa+Bb-\min\{Wa,Zb\}-a-b-c.
\end{equation}
The calculation also covers the boundary cases $A=W$ and $B=Z$.

Finally, the definition of $U$ and $V$ gives
\[
\frac{A}{b}=\frac{1-rV/q}{s}, \qquad \frac{B}{a}=\frac{1-sU/q}{r},\qquad \frac{W}{b}=\frac{V}{q},\qquad \frac{Z}{a}=\frac{U}{q},
\]
and
\[
\frac{c}{ab}=\frac{1}{rs}-\frac{U}{rq}-\frac{V}{sq}.
\]
Substituting these expressions into \eqref{F} yields
\[
\frac{F_0-F(a,b,c)}{ab}=\frac{(r-1)(s-1)}{rs}+\frac{s-1}{rq}U+\frac{r-1}{sq}V+\frac{\min\{U,V\}}q,
\]
which completes the proof.

\end{proof}

For instance, let $a=5$, $b=9$ and $c=13$. Since $13=5\cdot8-9\cdot3$, the corresponding interval is 
$[3/5,8/9]$, which contains the fraction $2/3$ of least denominator. Its parents are $1/2$ and $1/1$, giving $(A,B,W,Z)=(7,2,1,1)$. Substitution into \eqref{hilbert} yields
\[
\sum_{m\in\langle5,9,13\rangle}z^m=\frac{1-z^{18}-z^{35}-z^{39}+z^{44}+z^{48}}{(1-z^5)(1-z^9)(1-z^{13})},
\]
and consequently $F(5,9,13)=21$.

A whole family of examples is obtained by considering the gaps satisfying $2c\in S$. By \eqref{multiple},
these points belong to $R_{1,1}$, where
\begin{equation}\label{first}
\Drop(x,y)=\min\{x,1-y\},\qquad F_0-F(a,b,c)=\min\{bi,a(b-j)\}.
\end{equation}
In particular, taking $i=1$ and $j=b-1$, we obtain $F(a,b,F_0)=F_0-a$. We shall use this rectangle again
in establishing the optimal order of the error in Theorem~\ref{main}.

\section{Proof of Theorem~\ref{main}}
For every real number $t$, let
\begin{equation}\label{limit}
E_t=\{(x,y)\in\Tri:\Drop(x,y)\leq t\}, \qquad \Phi(t)=2\area(E_t).
\end{equation}
The factor two arises from the area of $\Tri$. On each Farey rectangle, the corresponding expression for
$\Drop$ takes values between $d$ and $d+\alpha+\beta+1/q=1-1/q$. Both affine pieces have nonzero gradients, so every level set is contained in a countable union of line segments. It follows that $\Phi$ is a continuous distribution function supported on $[0,1]$. We first compare the area of $E_t$ with the number of lattice points in the corresponding rational grid.
\begin{lemma}\label{order}
If $0<x\leq x'<y'\leq y<1$, then
\[
\Drop(x,y)\leq\Drop(x',y').
\]
\end{lemma}
\begin{proof}
Suppose first that the two points belong to a common grid with coprime denominators $a<b$. Write them as
$(i/a,j/b)$ and $(i'/a,j'/b)$. The corresponding gaps satisfy
\[
c=c'+a(j-j')+b(i'-i).
\]
Since both differences are nonnegative, we have $\langle a,b,c\rangle\subseteq\langle a,b,c'\rangle$,
which implies $F(a,b,c)\geq F(a,b,c')$. Proposition~\ref{exact} now gives the desired inequality.

For arbitrary real endpoints, choose $a=m$ and $b=m+1$. Round both left endpoints down to multiples of $1/a$ and both right endpoints up to multiples of $1/b$. This approximation preserves the inclusion of the two intervals. For sufficiently large $m$, each enlarged interval contains its original mediant and lies strictly
between its original parent fractions. Hence each point remains in its own Farey rectangle, even when the mediant coincides with an endpoint. Passing to the limit in \eqref{function} proves the assertion.
\end{proof}
The preceding lemma shows that every horizontal section of $E_t$ is an initial interval and every vertical section is a terminal interval, with empty sections allowed. This property permits us to estimate the difference
between the discrete and continuous distributions on the entire triangle.
\begin{proof}[Proof of \eqref{rate}]
Let $\mu_n$ denote uniform probability measure on $\{1/n,\ldots,(n-1)/n\}$ and let $\lambda$ denote
uniform probability measure on $(0,1)$. For every initial or terminal interval $I$, with either endpoint
convention, we have
\[
|\mu_n(I)-\lambda(I)|\leq\frac1n.
\]
Indeed, the left and right values of the discrete distribution function at $k/n$ are $(k-1)/(n-1)$ and $k/(n-1)$, respectively, both of which differ from $k/n$ by at most $1/n$.

Applying Lemma~\ref{order} and replacing the two measures successively, we obtain
\begin{align*}
&\left|(\mu_a\otimes\mu_b)(E_t)-(\lambda\otimes\lambda)(E_t)\right|\\&
\leq\left|((\mu_a-\lambda)\otimes\mu_b)(E_t)\right|+\left|(\lambda\otimes(\mu_b-\lambda))(E_t)\right| \leq\frac{1}{a}+\frac{1}{b}.
\end{align*}
Both product measures assign mass $1/2$ to $\Tri$. Conditioning on $\Tri$ and using Lemma~\ref{grid}
and Proposition~\ref{exact} gives
\[ 
|\Phi_{a,b}(t)-\Phi(t)| \leq \frac{2}{a}+\frac{2}{b}, 
\]
which establishes the upper estimate. For the lower estimate, assume $a\geq4$ and consider the grid points satisfying $i=1$ and
\[
\left\lceil\frac ba\right\rceil \leq b-j\leq \left\lfloor\frac b2\right\rfloor.
\]
By \eqref{first}, each of these points gives $D_{a,b}(c)=1/a$. Since $a\nmid b$, the number of such gaps is
\[
\left\lfloor\frac{b}{2}\right\rfloor -\left\lfloor\frac{b}{a}\right\rfloor \geq \frac{b-1}{2}-\frac{b}{4} \geq\frac{b}{8}.
\]
As $|\Gaps|<ab/2$, the distribution function $\Phi_{a,b}$ has a jump of at least $1/(4a)$ at $t=1/a$. A continuous function must differ from at least one of the two one-sided values by at least half the size of the jump. The continuity of $\Phi$ therefore gives
\[
\sup_{t\in\mathbb R} |\Phi_{a,b}(t)-\Phi(t)| \geq\frac1{8a},
\]
completing the proof of \eqref{rate}.

\end{proof}

If we further require $c>b$, then the three generators form a minimal generating set. Assuming that the
restricted sample is nonempty, this condition removes at most $b$ of the $|\Gaps|$ choices. Conditioning
therefore changes the probability of any event by at most $b/|\Gaps|=O(1/a)$, uniformly in $b>a$.
Consequently, the limiting distribution remains unchanged for these minimally generated triples.

We next evaluate the distribution function in \eqref{limit}. For $0\leq k<H$, let $T_{k,H}$ denote the distribution function of an affine function with vertex values $0,k,H$ on a uniformly sampled triangle.
For $0<z<k$, the sublevel triangle has side ratios $z/k$ and $z/H$ at the vertex of minimum value. For
$k\leq z<H$, the complementary triangle has side ratios $(H-z)/(H-k)$ and $(H-z)/H$ at the vertex of maximum value. Comparing the corresponding areas gives
\begin{equation}\label{triangle-law}
T_{k,H}(z)
=\begin{cases}
0,&\text{if}\quad z\leq0,\\
\frac{z^2}{kH},&\text{if}\quad 0<z<k,\\
1-\frac{(H-z)^2}{H(H-k)},&\text{if}\quad  k\leq z<H,\ z>0,\\
1,&\text{if}\quad z\geq H.
\end{cases}
\end{equation}
The second range is empty when $k=0$.

Conditional on $R_{r,s}$, the point $(U,V)$ is uniformly distributed on the unit square. On the triangle $U\geq V$, the vertex values of $\Drop-d$ are $0,\alpha,H$, while on the triangle $U\leq V$ they are $0,\beta,H$, where $H=\alpha+\beta+1/q$. Since each triangle carries half the probability of the corresponding rectangle, we obtain
\begin{equation}\label{mixture}
\Phi(t)=\sum_{\substack{r,s\geq1\\\gcd(r,s)=1}}\frac{T_{\alpha,H}(t-d)+T_{\beta,H}(t-d)}{rs(r+s)^2}.
\end{equation}
The series converges uniformly on the real line. Indeed, the omitted mass upon truncation at $q=r+s\leq Q$ is at most
\[
\sum_{q>Q}\frac{2}{q^2}\left(\sum_{r=1}^{q-1}\frac{1}{r(q-r)}\right)=4\sum_{q>Q}\frac{1}{q^3}\left(\sum_{r=1}^{q-1}\frac{1}{r}\right)=O\left(\frac{1+\log Q}{Q^2}\right).
\]
Although \eqref{mixture} determines $\Phi$ on the entire real line, the range $0\leq t\leq1/2$ admits a more explicit expression.

\begin{proof}[Proof of \eqref{spline}]
For $0\leq t\leq1/2$, a rectangle contributes positive area only when $d<t$. If $3\leq r<s$, then
\[
d=\left(1-\frac{1}{r}\right)\left(1-\frac{1}{s}\right)\geq\frac{2}{3}\cdot\frac{3}{4}=\frac{1}{2}.
\]
By symmetry and coprimality, it is sufficient to consider the pair $(1,1)$, the pairs $(1,n)$ for $n\geq2$, and the pairs $(2,n)$ for odd $n\geq3$, together with their transposes. We shall use the following identity obtained from \eqref{triangle-law},
\begin{equation}\label{truncate}
T_{k,H}(z)=\frac{z_+^2}{kH}-\frac{(z-k)_+^2}{k(H-k)},\quad 0<k<H,\quad z\leq H.
\end{equation}

For $R_{1,1}$, the contribution to \eqref{mixture} is $(1-(1-2t)^2)/2=2t-2t^2$. For $(r,s)=(1,n)$, $n\geq2$, the parameters satisfy $d=\beta=0$, $\alpha=(n-1)/(n+1)$ and $H=n/(n+1)$. Substituting \eqref{truncate} and $T_{0,H}(t)=2t/H-t^2/H^2$ into \eqref{mixture}, we find that the pairs $(1,n)$ and $(n,1)$ together contribute
\begin{equation}\label{one-parent}
\frac{2}{n(n+1)^2}\bigl(T_{\alpha,H}(t)+T_{0,H}(t)\bigr)=\frac{4t}{n^2(n+1)}+\frac{2t^2}{n^3(n-1)}
\mathbf{1}_{\{n=2\}}\left(t-\frac13\right)_+^2.
\end{equation}
Only $n=2$ requires a correction, since $\alpha\geq1/2$ for $n\geq3$. By partial fractions,
\[
\sum_{n\geq2}\frac1{n^2(n+1)}=\zeta(2)-\frac32,\qquad \sum_{n\geq2}\frac1{n^3(n-1)}=3-\zeta(2)-\zeta(3).
\]
Summing \eqref{one-parent} and adding the contribution of $R_{1,1}$ gives
\begin{equation}
4\bigl(\zeta(2)-1\bigr)t+\bigl(4-2\zeta(2)-2\zeta(3)\bigr)t^2-(t-\tau_3)_+^2.
\label{partial-spline}
\end{equation}

For the remaining pairs $(2,n)$ with odd $n\geq3$, put $q=n+2$. The parameters are now
\[
d=\tau_n,\qquad \alpha=\frac{n-1}{2q},\qquad \beta=\frac1{nq},\qquad H=\frac{n^2+n+2}{2nq}.
\]
Since $d+\alpha>1/2$ and $d+\beta=\tau_{n+2}$, the two orientations together contribute
\begin{align*}
&\frac{1}{nq^2}\left[ \frac{\alpha^{-1}+\beta^{-1}}{H}(t-\tau_n)_+^2-\frac{(t-\tau_{n+2})_+^2}{\beta(H-\beta)}\right]\\&=\frac{2(n^2-n+2)}{(n-1)(n^2+n+2)}(t-\tau_n)_+^2-\frac{2}{n+1}(t-\tau_{n+2})_+^2.
\end{align*}

At the knot $\tau_n$, the preceding negative coefficient is $-2/(n-1)$, including the initial coefficient $-1$
at $\tau_3$ in \eqref{partial-spline}. Combining these coefficients gives
\[
\frac{2(n^2-n+2)}{(n-1)(n^2+n+2)}-\frac{2}{n-1}=-\frac{4n}{(n-1)(n^2+n+2)}.
\]
This establishes \eqref{spline} for $0\leq t<1/2$. Only finitely many correction terms are active for each such $t$. Since the coefficients are $O(n^{-2})$, the resulting series converges uniformly up to $1/2$, and continuity gives the endpoint case. The proof of Theorem~\ref{main} is complete.
\end{proof}

It follows from \eqref{spline} that $\Phi$ is continuously ifferentiable on $(0,1/2)$. For every odd integer
$n\geq3$, the second derivative has a nonzero jump at $\tau_n$, given by
\[
\Phi''(\tau_n+)-\Phi''(\tau_n-)=-\frac{8n}{(n-1)(n^2+n+2)}.
\]
Since the sequence $\tau_n$ increases to $1/2$, the limiting distribution admits no finite piecewise
polynomial representation on $[0,1/2]$.

\section{The Mean Decrease in the Frobenius Number}

The preceding section gives an explicit expression for the limiting distribution on the first half of the unit
interval. To determine its mean, we may integrate the piecewise affine function directly over the entire
triangle. This calculation leads naturally to the harmonic double series studied by Tornheim \cite{Tornheim}.
For convenience, write
\[
T(i,j,k)=\sum_{r,s\geq1}\frac{1}{r^is^j(r+s)^k},\qquad Z(i,j)=\sum_{m>n\geq1}\frac{1}{m^in^j}.
\]
Only absolutely convergent series occur in the following calculations. We first establish the particular evaluations needed for the proof of Theorem~\ref{mean}.
\begin{lemma}\label{values}
Let $P=\zeta(2)\zeta(3)$. Then
\begin{align}
T(1,1,3)&=4\zeta(5)-2P,
\label{T113}\\
T(2,2,1)&=2P-3\zeta(5),
\label{T221}\\
T(2,2,2)&=\frac13\zeta(6).
\label{T222}
\end{align}
\end{lemma}
\begin{proof}
Splitting the product $\zeta(2)\zeta(3)$ according to the relative order of the two summation indices gives
\begin{equation}\label{product}
Z(2,3)+Z(3,2)=P-\zeta(5).
\end{equation}
On the other hand, for $m>n$, one has the identity
\[
\frac{1}{m^2n^3}+\frac{1}{m^3n^2}+\frac{1}{m^4n}=\frac{1}{m-n}\left(\frac1{mn^3}-\frac1{m^4}\right).
\]
Summing over all $m>n\geq1$ yields
\begin{equation}\label{sum-formula}
Z(2,3)+Z(3,2)+Z(4,1)=\zeta(5).
\end{equation}
Indeed, if $H_j=\sum_{u=1}^j1/u$ and $H_0=0$, the two terms on the right-hand side of the preceding
identity give
\[
\sum_{n\geq1}\frac{H_n}{n^4}-\sum_{m\geq1}\frac{H_{m-1}}{m^4}=\zeta(5).
\]
Combining \eqref{product} and \eqref{sum-formula}, we obtain
\[
Z(4,1)=2\zeta(5)-P.
\]

The elementary recurrence
\begin{equation}\label{Trecurrence}
T(i,j,k)=T(i-1,j,k+1)+T(i,j-1,k+1)
\end{equation}
follows by writing $r+s$ in the numerator of the corresponding summand. Since $T(0,j,k)=Z(k,j)$,
we have
\[
T(1,1,3)=2Z(4,1)=4\zeta(5)-2P.
\]
Applying \eqref{Trecurrence} successively gives
\[
\begin{aligned}
P&=T(2,3,0)\\
&=T(2,2,1)+T(1,3,1)\\
&=T(2,2,1)+Z(2,3)+Z(3,2)+T(1,1,3).
\end{aligned}
\]
Substitution of \eqref{product} and \eqref{T113} now yields $T(2,2,1)=2P-3\zeta(5)$.

For the last evaluation, the same recurrence gives
\begin{equation}\label{T222-first}
T(2,2,2)=2Z(4,2)+4Z(5,1).
\end{equation}
Alternatively, putting $q=r+s$, we have
\[
\frac{1}{r^2s^2q^2}=\frac{1}{r^4}\left(\frac{1}{s^2}+\frac{1}{q^2}\right)-\frac{2}{r^5}\left(\frac{1}{s}-\frac{1}{q}
\right).
\]
Summing first with respect to $s$ and then with respect to $r$, we obtain
\begin{align}
T(2,2,2)&=2\zeta(2)\zeta(4)-3\zeta(6) \notag\\
&-Z(4,2)-2Z(5,1).
\label{T222-second}
\end{align}
Combining \eqref{T222-first} and \eqref{T222-second} and using the classical identity $\zeta(2)\zeta(4)=7\zeta(6)/4$ gives
\[
\frac32T(2,2,2) = 2\zeta(2)\zeta(4)-3\zeta(6)=\frac12\zeta(6).
\]
This proves \eqref{T222}.
\end{proof}

We are now in a position to evaluate the mean of the limiting distribution. The main observation is that the conditional mean on each Farey rectangle depends only on the two parent denominators. Consequently,
summing over the rectangles reduces the problem to the three harmonic double series evaluated above.
\begin{proof}[Proof of Theorem~\ref{mean}]
Let
\[
M=\int_0^1(1-\Phi(t))\,dt.
\]
Since $U$ and $V$ are uniformly distributed on the unit square conditional on $R_{r,s}$, we have
\[
\mathbb E(U)=\mathbb E(V)=\frac12,\qquad \mathbb E(\min\{U,V\})=\int_0^1(1-u)^2\,du=\frac13.
\]
By \eqref{function}, the conditional mean of the normalized Frobenius difference on $R_{r,s}$ is
\begin{align}
d+\frac{\alpha+\beta}{2}+\frac{1}{3q}&=1-\frac{q}{2rs}+\frac{1}{2rs}-\frac{2}{3q},
\label{conditional-mean}
\end{align}
where $q=r+s$. Since the probability of the rectangle is $2/(rsq^2)$, summation over all ordered coprime
pairs gives
\begin{equation}\label{mean-series}
M=1-\sum_{\substack{r,s\geq1\\\gcd(r,s)=1}}\frac{1}{r^2s^2(r+s)}+\sum_{\substack{r,s\geq1\\\gcd(r,s)=1}}
\frac{1}{r^2s^2(r+s)^2}-\frac{4}{3}\sum_{\substack{r,s\geq1\\\gcd(r,s)=1}}\frac{1}{rs(r+s)^3}.
\end{equation}
Separating the summation indices according to theirbgreatest common divisor, we obtain
\[
T(i,j,k)=\sum_{d\geq1}\frac1{d^{i+j+k}}\sum_{\substack{r,s\geq1\\\gcd(r,s)=1}}\frac1{r^is^j(r+s)^k}=
\zeta(i+j+k)\sum_{\substack{r,s\geq1\\\gcd(r,s)=1}}\frac1{r^is^j(r+s)^k}.
\]
Thus \eqref{mean-series} becomes
\begin{align*}
M&=1-\frac{T(2,2,1)}{\zeta(5)}+\frac{T(2,2,2)}{\zeta(6)}-\frac{4T(1,1,3)}{3\zeta(5)}\\
&=1-\frac{2P-3\zeta(5)}{\zeta(5)}+\frac{1}{3}-\frac{4(4\zeta(5)-2P)}{3\zeta(5)}=\frac{2\zeta(2)\zeta(3)}{3\zeta(5)}-1,
\end{align*}
where the second equality follows from Lemma~\ref{values}.

Finally, since $0\leq D_{a,b}(c)\leq1$, the empiricalmean satisfies
\[
\frac1{|\Gaps|}\sum_{c\in\Gaps}D_{a,b}(c)=\int_0^1(1-\Phi_{a,b}(t))\,dt.
\]
Integrating the uniform estimate in \eqref{rate} yields
\[
\left|\frac1{|\Gaps|}\sum_{c\in\Gaps}D_{a,b}(c)-M\right|\leq\frac2a+\frac2b.
\]
Multiplication by $ab$ gives
\[
\left|\frac1{|\Gaps|}\sum_{c\in\Gaps}\bigl(F_0-F(a,b,c)\bigr)-Mab\right|\leq2(a+b).
\]
Since $a<b$, the error is $O(b)$, proving Theorem~\ref{mean}.
\end{proof}

As an immediate consequence of Theorem~\ref{mean},we obtain an asymptotic expression for the average
Frobenius number itself.
\begin{corollary}\label{mean-F}
For coprime integers $2\leq a<b$,
\[
\frac1{|\Gaps|}\sum_{c\in\Gaps}F(a,b,c)=\left(2-\frac{2\zeta(2)\zeta(3)}{3\zeta(5)}\right)ab+O(b).
\]
\end{corollary}
\begin{proof}
The assertion follows from \eqref{average} and $F_0=ab-a-b$.
\end{proof}

For comparison, Table~\ref{numerical} lists the empirical mean $\overline D$ of the normalized Frobenius difference and the proportion of gaps for which the decrease does not exceed $ab/4$. The values were computed using \eqref{F}, and the last row gives the corresponding limits obtained from Theorems~\ref{main} and \ref{mean}.
\begin{table}[htbp]
\centering
\medskip
\begin{tabular}{rrrrr}
\toprule
$a$ & $b$ & $|\Gaps|$ &
$\overline D$ & $\Phi_{a,b}(1/4)$\\
\midrule
31   & 47   & 690    & 0.286019 & 0.501449\\
101  & 151  & 7500   & 0.275765 & 0.531867\\
401  & 601  & 120000 & 0.272387 & 0.538208\\
1009 & 1511 & 761040 & 0.271705 & 0.538451\\
\midrule
\multicolumn{3}{l}{Limit}
& 0.271258 & 0.539060\\
\bottomrule
\end{tabular}
\caption{The empirical mean and the distribution at the threshold $1/4$.}
\label{numerical}
\end{table}

An independent verification of \eqref{F} was carried out for all $885$ coprime pairs satisfying $2\leq a<b\leq55$ and their $337\,298$ corresponding choices of $c$. For each pair, the membership indicators $B_m$ of $S$ were computed up to $F_0$ by setting $B_0=1$ and $B_m=\max\{B_{m-a},B_{m-b}\}$ for $m>0$, with negative indices assigned zero. For each gap $c$, the sequence $B$ was copied to $C$, followed by the successive updates
\[
C_m\gets\max\{C_m,C_{m-c}\},\qquad m=c,c+1,\ldots,F_0.
\]
The resulting sequence records membership in $\langle a,b,c\rangle$. The last zero of $C$, or $-1$
when no zero occurred, agreed with \eqref{F} in every tested case.

The preceding results establish a connection between the enumeration of lattice points associated with
two-generator numerical semigroups and the distribution of Frobenius numbers after adjoining an additional
generator. The Farey partition provides a common description of the normalized differences, while
integration over its rectangles leads to explicit expressions involving harmonic double series. It would be interesting to determine analogous formulae for higher moments of the limiting distribution and to investigate the joint variation of the Frobenius number and the genus under the addition of a gap.
\section*{Acknowledgements}
The author would like to thank the anonymous referees for valuable
suggestions and insightful questions to improve the presentation. And we declare that we only use artificial intelligence, include \emph{ChatGPT and Claude}, for literature search and language polishing. This research received no financial support.


\begin{thebibliography}{[BD04]}
\normalsize
\bibitem[AM14]{AM}
F. Aguil\'o and C. Mariju\'an,
\emph{Classification of numerical 3-semigroups by means of l-shapes},
Semigroup Forum 88 (2014), 670--688.

\bibitem[BBD97]{BBD}
D. Baney, S. Beslin and V. DeAngelis,
\emph{Farey tree and distribution of small denominators},
Topology Proc. 22 (1997), 23--37.

\bibitem[D03]{Denham}
G. Denham,
\emph{Short generating functions for some semigroup algebras},
Electron. J. Combin. (2003), R36.

\bibitem[L15]{Li}
H. Li,
\emph{Effective limit distribution of the Frobenius numbers},
Compos. Math. 151 (2015), no.~5, 898--916.

\bibitem[M10]{Marklof}
J. Marklof,
\emph{The asymptotic distribution of Frobenius numbers},
Invent. Math. 181 (2010), no.~1, 179--207.

\bibitem[BS62]{BS}
J. E. Shockley and A. Brauer,
\emph{On a problem of Frobenius},
1962.

\bibitem[T50]{Tornheim}
L. Tornheim,
\emph{Harmonic double series},
Amer. J. Math. 72 (1950), no.~2, 303--314.

\bibitem[U10]{Ustinov}
A. V. Ustinov,
\emph{On the distribution of Frobenius numbers with three arguments},
Izv. Ross. Akad. Nauk Ser. Mat. 74 (2010), no.~5, 145--170.

\end{thebibliography}
\end{document}